\documentclass[11pt]{amsart}

\usepackage{amsmath}
\usepackage{fullpage}
\usepackage{xspace}
\usepackage[psamsfonts]{amssymb}
\usepackage[latin1]{inputenc}
\usepackage{graphicx,color}
\usepackage[curve]{xypic} 
\usepackage{hyperref}
\usepackage{graphicx}
\usepackage[greek,english]{babel}

\usepackage{amsmath}%
\usepackage{amsthm}%
\usepackage{amscd}
\usepackage{amsfonts}%
\usepackage{amssymb}%
\usepackage{graphicx}

\usepackage{mathrsfs}

\usepackage{tikz}
\usetikzlibrary{matrix,arrows}

\usepackage{tikz-cd}

\newtheorem{theorem}{Theorem}[section]

\newtheorem{lemma}[theorem]{Lemma}

\theoremstyle{remark}

\numberwithin{equation}{section}

\newcommand{\Acal}{\mathscr{A}}

\newcommand{\Pcal}{\mathscr{P}}

\newcommand{\Z}{\mathbb{Z}}

\newcommand{\F}{\mathbb{F}}
\newcommand{\Q}{\mathbb{Q}}
\newcommand{\R}{\mathbb{R}}

\newcommand{\E}{\mathbb{E}}

\newcommand{\rad}{\mathrm{rad}}

\newcommand{\range}{\mathrm{range}}

\makeatletter
\@namedef{subjclassname@2020}{%
  \textup{2020} Mathematics Subject Classification}
\makeatother

  \DeclareFontFamily{U}{wncy}{}
    \DeclareFontShape{U}{wncy}{m}{n}{<->wncyr10}{}
    \DeclareSymbolFont{mcy}{U}{wncy}{m}{n}
    \DeclareMathSymbol{\Sha}{\mathord}{mcy}{"58}

\begin{document}
\title[]{A bound related to the $abc$ conjecture}

\author{Hector Pasten}
\address{ Departamento de Matem\'aticas,
Pontificia Universidad Cat\'olica de Chile, and CENIA. Chile}
\email[H. Pasten]{hector.pasten@uc.cl}%


\thanks{Supported by ANID Fondecyt Regular grant 1230507 from Chile, and the National Center for Artificial Intelligence (CENIA) under Grant FB210017 Basal ANID}
\date{\today}

\begin{abstract} For a triple $a,b,c$ of coprime positive integers with $a+b=c$ we let $R$ be the radical of $abc$. Classical work by Stewart--Tijdeman and Stewart--Yu showed that for such triples one has $\log \log c \ll \log R$, which can be seen as an exponential version of the $abc$ conjecture. Recent work by Zhang proposes a proof of $\log\log c = o(\log R)$, that is, a subexponential bound. Motivated by Zhang's work, we show $\log\log c \ll (\log R)/\log\log R$.
\end{abstract}

\maketitle



\section{Introduction}

The celebrated $abc$ conjecture of Masser and Oesterl\'e states that given $\epsilon>0$ there is $\kappa_\epsilon>0$ such that for all triples of coprime positive integers $a,b,c$ with $a+b=c$ one has 
$$
c\le \kappa_\epsilon\, \rad(abc)^{1+\epsilon}.
$$
From now on $a,b,c$ are always assumed to be coprime positive integers with $a+b=c$, and we let $R=\rad(abc)$; we might implicitly discard finitely many such triples to make sure that the logarithms that appear are well-defined. 

To the best of our knowledge the $abc$ conjecture remains open and even the weaker version
$$
\log c \ll \log R
$$
seems out of reach at present\footnote{Although these days one never knows...}. Nevertheless, exponential bounds are available from \cite{StewartTijdeman, StewartYu1, StewartYu2, MurtyPasten} and the strongest one of these is due to Stewart--Yu \cite{StewartYu2}:
$$
\log c \ll_\epsilon R^{1/3+\epsilon},\qquad \epsilon>0.
$$
All these bounds take the form $\log\log c \ll \log R$. Recently, Zhang \cite{Zhang} has proposed a proof of a subexponential bound:
$$
\log c \ll_\epsilon R^{\epsilon},\qquad \epsilon>0
$$
or, what is the same, $\log \log c \le o(\log R)$. Inspired by Zhang's ideas and building on our previous work \cite{Pasten} we present here a further improvement:

\begin{theorem}\label{ThmMain} As $a,b,c$ vary over coprime positive integers with $a+b=c$, we have
$$
\log\log c \ll \frac{\log R}{\log \log R}.
$$
That is, there is a constant $\kappa>0$ such that for all but finitely many such triples we have
$$
\log c \le R^{\kappa/\log\log R}.
$$
\end{theorem}
While the underlying ideas are close to those of \cite{Zhang}, our argument is not just bookkeeping and, in fact, it departs from Zhang's approach at a technical level in several crucial points. 

\subsection*{Notation.} For a prime $p$ the $p$-adic valuation on $\Q$ is written $v_p(-)$. If $n$ is a non-zero integer, its radical $\rad(n)$ is the largest squarefree divisor of it. Given an integer $Q>1$, a rational number $x$ is a $Q$-unit if the (reduced) numerator and denominator of $x$ are coprime to $Q$. 

We will use multi-indices consisting of finitely many non-negative integers. If $y=(y_i)$ is a multi-index then $|y|=\sum_i y_i$. For real numbers $w_i$ and non-negative integers $\nu_i$ we write
$$
w^y = \prod_i w_i^{y_i}\quad\mbox{ and }\quad \binom{y}{\nu} = \prod_i \binom{y_i}{\nu_i} 
$$
If $S$ is a finite set and $\psi:S\to\Q$ is not identically $0$, its height is
$$
h_S(\psi)=\log\max_{s\in S} |x_s|
$$
where $(x_s)_s$ is proportional to $(\psi(s))_s$ and the $x_s$ are integers without a common prime divisor; they are unique up to a choice of sign.

Variables are always taken large enough for the logarithms to be defined. With $a,b,c,R$ as in the introduction, we note that for a fixed $R$ only finitely many triples $(a,b,c)$ are possible (say, by the $S$-unit equation) so we always consider $R\to \infty$ as the triples vary.


\section{Injectivity}

Let $m\ge 2 $ be an integer, $q$ a prime, and take integers $v_i\equiv i \bmod m$ for each $0\le i<m$. We write $D=(m+1)q$ and $K= D+q$. Let $\Pcal_D$ be the space of polynomials over $\Q$ of $m+1$ variables and weighted degree $<D$, where the first variable has weight $q$ and the others have weight $1$. Write
$$
V=\{(x,y)\in\Z\times\Z_{\ge0}^m: |y|\le K\mbox{ and }0\le mqx+v\cdot y<K\},
  \qquad S=V\cup(V+e'),
$$
where $e'=(1,0,...,0)$. Although the notation does not indicate it, $V$ depends on $m,q,K$. 

The next lemma is a variation of some computations that already appear in \cite{Zhang}.

\begin{lemma}[Injectivity of evaluation]\label{LemmaInjectivity} The map $\Pcal_D \to \Q^V$ of restriction to $V$ (i.e. evaluation) is injective.
\end{lemma}
\begin{proof} Suppose $0\ne P\in\Pcal_D$ vanishes on $V$. The lattice region $\Omega$ defined by $y\ge0$ and $mqx+v\cdot y\ge0$ is Zariski dense. We scale $P$: clear denominators and divide by the largest power of $q$ common to the values of $P$ on $\Omega$. While the new $P$ need not have integral coefficients, its values on $\Omega$ are now integral and at least one is nonzero modulo $q$. 

Note that $V\subseteq \Omega$. We will construct certain auxiliary $\F_q$-valued function $\ell$ which will not be identically zero, due to the normalization of $P$ on $\Omega$. Then we will show by algebraic means that the vanishing of $P$ on $V$ implies that actually $\ell$ is identically $0$ (in $\F_q$); a contradiction.

On $\Acal=\F_q[u,T_0,\ldots,T_{m-1}]$ define a nonzero linear functional by
$$
 \ell(u^jT^y)=
 \begin{cases}
 P((j-v\cdot y)/(mq),y)\bmod q,& j\equiv v\cdot y\bmod{mq},\\
 0,&\text{otherwise}.
 \end{cases}
$$
Choose $a_i\ge0$ congruent to $v_i$ modulo $mq$. Let us define $U=u^m-1$ and $H_i=u^{a_i}T_i-1$. With cyclic indices the ideal $I=(U,\{H_i\}_i)$ equals the ideal $(T_0-1,\{uT_i-T_{i-1}\}_i)$; indeed, taking quotients by either of them identifies with $\F_q[u]/(u^m-1)$ via $T_i=u^{m-i}$ (for the second eliminate the $T_i$ backwards from $T_0=1$).

Multiplication by $U^q=u^{mq}-1$ or by $H_i$ preserves the support congruence classes of $\ell$. On its support, these give forward differences in the directions of $e'=(1,0,...,0)$ and of $((a_i-v_i)/(mq),e_i)$ respectively, where $e_i$ are the canonical unit vectors of $\Q^m$. Over $\Q$, the differences lower the weighted degree by $q$ and at least by one, respectively. Thus $\ell(U^{qr}H^\nu\Acal)=0$ if $qr+|\nu|\ge D$. 

Rounding an exponent of $U$ down to a multiple of $q$ leaves a remainder of at most $q-1$, so $\ell(I^K)=0$. Note that the elements $T_i$ span $\Acal/I$. By reducing coefficients modulo $I$ at each successive power of that ideal, we see that $\Acal/I^K$ is spanned by products of one $T_i$ and less than $K$ generators from the second presentation of $I$. Each resulting monomial $u^jT^y$ has $j<K$ and $|y|\le K$ so $\ell$ annihilates them because $P$ vanishes on $V$. As we already have established $\ell(I^K)=0$, it follows that $\ell=0$, a contradiction.
\end{proof}


\section{Lower bound for the height}

We keep the notation introduced in the previous section. The proof of the next lemma using non-vanishing determinants to give a lower bound for the height pertains to a long tradition in Diophantine approximation and transcendence theory. 
\begin{lemma}[Height inequality]\label{LemmaHeight}
Suppose that $|v_i|\le mq/2$. Let $Q\ge 2$ be an integer and let $z,w_i$ be rational $Q$-units with $z\ne 1$ and $z\equiv 1\pmod{Q^q}$. If there are a real number $t>0$ and positive integer $Q$-units $\rho_*,\rho_i\le e^t$ that satisfy $\rho_iw_i\equiv\rho_*\pmod Q$, then for $\psi(x,y)=z^xw^y$ we have
\begin{equation}\label{EqnHeight}
 \frac{\log Q-t}{2}\le\frac{h_S(\psi)}{D} + \frac{t}{m+1}+O(m2^m).
\end{equation}
\end{lemma}
\begin{proof}
Assume $t\le\log Q$, for otherwise the result is immediate. Let us define $n=n(x)=x+\lceil K/2\rceil$. On $S$ we have 
$$
0\le x+v\cdot y/(mq)<2+2/m, 
$$
so $n\ge 0$ and $n+|y|=O(D)$. We define $\gamma$ by the condition $b_s=\gamma z^nw^y$ where $b_s$ are the primitive integer coordinates for $(\psi(s))_s$. The number $\gamma$ is a $Q$-unit by primitivity.

We write $f_i=\rho_iw_i/\rho_*$ and let us form a matrix with the integer rows described below, with one column for each $s=(x,y)\in S$:
$$
 A_{r,\nu}(s)=\binom nr\binom y\nu\quad(qr+|\nu|<D),\qquad
 C_\beta(s)=b_s\binom y\beta\rho_*^{K-|y|}\rho^{y-\beta}\quad(|\beta|<D/2),
$$
taking $C_\beta(s)=0$ unless $y\ge\beta$. 

These rows are jointly independent on $S$. Indeed, a row relation  gives $P+z^nf^yG(y)=0$ on $S$, with $P\in\Pcal_D$
and $\deg G<D/2$. Comparing $s$ and $s+e'$ for $s\in V$ gives $P(x+1,y)-zP(x,y)=0$
on $V$, hence identically by Lemma \ref{LemmaInjectivity}. Its top weighted part is $(1-z)P_{\mathrm{top}}$,
so $P=0$, and the same lemma gives $G=0$. The binomial polynomials in each family are independent, so all coefficients of the aforementioned row relation vanish.

Choose a nonzero square minor $\Delta$ using all $N=N_0+N_1$ rows, where $N_0$ and $N_1$ count the two families. The binomial theorem expands each $C_\beta$ as
$$
C_\beta(s)=\gamma\rho_*^{K-|\beta|}w^\beta \sum_{r\ge0,\ \nu\ge\beta} A_{r,\nu}(s)\binom{\nu}{\beta}(z-1)^r(f-1)^{\nu-\beta}.
$$
The expansion is finite for each $s\in S$. Its coefficient at $(r,\nu)$ is divisible by $Q^{qr+|\nu|-|\beta|}$, since $Q^q\mid z-1$ and $Q\mid f_i-1$ in the ring of rational numbers with denominator coprime to $Q$. Subtracting the terms of weight $<D$ therefore leaves a row divisible by $Q^{D-|\beta|}$. Consequently $Q^{\sum_\beta(D-|\beta|)}\mid\Delta$ in $\Z$.

The $A$ entries are $\exp(O(D))$ in absolute value and we have the bound
$$
|C_\beta(s)|\le 2^K\exp(h_S(\psi)+(K-|\beta|)t).
$$
Writing $\nu=2\beta+\eta$ with $\eta\in\{0,1\}^m$ gives $N_0\le(m+1)2^m N_1$. Here, $|\beta|<D/2$, and $r$ has at most $m+1$ choices.  We also have $N\le(m+2)\binom{D+m-1}{m}$, so $\log N=O(D)$. Hadamard's inequality yields 
$$
\log|\Delta|\le N_1h_S(\psi)+\sum_\beta(K-|\beta|)t+O(ND),
$$ 
and the previously established divisibility of $\Delta$ now gives
$$
 \sum_\beta(D-|\beta|)(\log Q-t)\le N_1(h_S(\psi)+qt)+O(ND).
$$
Dividing by $DN_1$ and using that the first sum has $N_!$ terms, that $D-|\beta|>D/2$, and that $q/D=1/(m+1)$, proves \eqref{EqnHeight}.
\end{proof}


\section{An application of Erd\"os--Tur\'an}

\begin{lemma}[Enough points in arcs]\label{LemmaArcs}
Let $J$ consist of $N\ge1$ distinct residue classes modulo a positive integer $A$. Let us fix $X\ge1$ and $0<\xi<1/4$. Except for $O((X+A)/(N\xi^3))$ integers $r\in(X,2X]$, every arc of radius $\xi$ in the circle $\R/\mathbb Z$ contains at least $N\xi$ of the classes $rj/A$ with $j\in J$, counted with multiplicity. The implicit constant is absolute.
\end{lemma}
\begin{proof}
For $b\ge1$ let us define the exponential sums $S_b(r)=\sum_{j\in J}e^{2\pi i brj/A}$. For each $j$, at most
$\gcd(A,b)$ of the residue classes $k\in J$ satisfy $b(j-k)\equiv 0\pmod A$. Using orthogonality over a period
and then periodicity gives
$$
\sum_{r=1}^A|S_b(r)|^2\le AN\gcd(A,b)\quad\mbox{ and }\quad \sum_{X<r\le2X}|S_b(r)|^2\ll b(X+A)N.
$$
An arc of radius $\xi$ with less than $N\xi$ of the points under consideration has (non-normalized) discrepancy at least $N\xi$, since its length is $2\xi$. The Erd\"os--Tur\'an inequality \cite{ErdosTuran} then gives
$$
\frac{N}{L}+\sum_{b\le L}|S_b(r)|/b\gg N\xi
$$ 
for $L=\lceil C/\xi\rceil$ with $C>1$ arbitrary, where the implicit constant is absolute and independent of $C$. Choosing $C$ as a large enough absolute constant then yields for the exceptional values of $r$:
$$
\sum_{b\le L}|S_b(r)|/b\gg N\xi.
$$
Taking the $\ell^2$ norm over all $r\in(X,2X]$ and using the triangle inequality gives
$$
\begin{aligned}
\left\|\left(\sum_{b\le L}\frac{|S_b(r)|}{b}\right)_r\right\|_2 &=\left\|\sum_{b\le L}\left(\frac{|S_b(r)|}{b}\right)_r\right\|_2 \le\sum_{b\le L}\left\|\left(\frac{|S_b(r)|}{b}\right)_r\right\|_2\\
& \ll \sqrt{(X+A)N}\sum_{b\le L} b^{-1/2}\ll \sqrt{L(X+A)N}.
\end{aligned}
$$
Let $\E$ be the number of exceptional values of $r$. We note that
$$
\left\|\left(\sum_{b\le L}\frac{|S_b(r)|}{b}\right)_r\right\|_2^2 \gg (N\xi)^2\E.
$$
Comparing the previous bounds gives the claimed count.
\end{proof}


\section{Proof of Theorem \ref{ThmMain}}


\subsection{Setup} We keep the notation of the statement. For each triple $(a,b,c)$ we define the quantities
$$
H=\log c,\qquad W=\log R,\qquad m=\lfloor\log W\rfloor,\quad\mbox{and}\quad E=W/m.
$$
We argue by contradiction: suppose the bound fails. Then there is a sequence of triples $(a,b,c)$ with $R\to\infty$ such that
$$
\frac{\log H}{E}\longrightarrow\infty.
$$
From now on we only work with such a sequence.

Order $a\le b$ and write $z=-a/b=-\alpha^e$, where $\alpha_k$ runs over the primes dividing $ab$ and $e_k$ are the exponents in $z=-a/b$.

From now on we write $A=\max_k|e_k|$.  We have the bounds 
$$
(H-\log2)/W\le A\le H/\log2
$$ 
because $b\ge c/2$ and $\log b\le AW$. In particular, $\log A/E\to\infty$.

From our previous work \cite{Pasten} we have the bound
$$
\prod_{p\mid R} v_p(abc) \ll R^3,
$$
that is
$$
\sum_{p\mid abc}\log v_p(abc)\le 3W+O(1). 
$$

In particular $\log A\ll W$ and at most $O(W/\log A)=o(m)$ values of $k$ have $|e_k|>\sqrt{A}$.


\subsection{The modulus and corrections}
Define $d=\lfloor H/(2W)\rfloor$ and $Q_0=\prod_{p\mid c}p^{\lfloor v_p(c)/d\rfloor}$. Then $Q_0^d\mid c$ and $H-dW\le d\log Q_0\le H$, since rounding loses no more than $d\log\rad(c)$. Thus, $W\le\log Q_0\ll W$. Let us write
$$
 G=\min\{(\log A)/4,(\log Q_0)/2\}\mbox{ and } M=\lfloor Q_0e^{-G}\rfloor .
$$
Then $G/E\to\infty$, since $\log A/E\to\infty$ and $\log Q_0/E\ge m$.

For $1\le j<\sqrt A/(3m)$, let us round $(j/A)e$ to a nearest integer vector $f(j)$ and set $p(j)=f(j)-(j/A)e$. Divide $[-1/2,1/2]$ at $(n+1/2)/m$, assigning endpoints consistently. If $|e_k|\le\sqrt{A}$, then $|je_k/A|<1/(3m)$, so $p_k(j)$ stays in the central interval. At most $o(m)$ coordinates vary between intervals. Each has no more than $m+2$ choices, hence, the number $B$ of occupied boxes satisfies $\log B=o(m\log m)=o(E)$.

Group the pairs $(j,\rho)$, for $1\le\rho\le M$, by the box of $p(j)$ and the residue class of $\rho\alpha^{f(j)}$ modulo $Q_0$. Since $M\asymp Q_0e^{-G}$, at least one of the $Q_0 B$ possible classes contains
$$
 N\gg\frac{\sqrt{A}\,e^{-G}}{mB}\ge\frac{A^{1/4}}{mB}\gg A^{1/5}
$$
pairs. Here we used $\log(mB)=o(\log A)$. We observe that their indices are distinct because $M<Q_0$ and $\alpha^{f(j)}$ is a $Q_0$-unit. If $u$ is the common residue class, $g=\gcd(u,Q_0)$ equals $\gcd(\rho,Q_0)$ for every selected pair. Let us divide the correction factors and $Q_0$ by $g$, writing $Q=Q_0/g$ and retaining $\rho$ for the new correction factors. The products $\rho\alpha^{f(j)}$ are congruent modulo $Q$, and furthermore, now to a $Q$-unit. Moreover, $Q^d\mid c$ and $1\le\rho\le Qe^{-G}=e^t$, where 
$$
t=\log Q-G\ll W.
$$


\subsection{Choice of a prime}
Apply Lemma \ref{LemmaArcs} on the selected indices, which we note are distinct modulo $A$ since
$0<j<A$. Let us select $X=d/2$ and $\xi=1/(4m)$. Since $A/X\ll W$ and $\log X\ll W$, the exceptional
set $\E$ satisfies
$$
\frac{\#\E}{X/\log X}\ll \left(1+\frac AX\right)\frac{m^3\log X}{N}\ll \frac{W^2m^3}{N}=o(1).
$$
The prime number theorem then affords a non-exceptional prime $q\in(d/2,d]$. 

Let us fix a selected pair $(j_*,\rho_*)$. For $0\le i<m$, choose a further pair $(j_i,\rho_i)$ with $qj_i/A$ landing, modulo $\Z$, in the arc of radius $\xi$ about $qj_*/A+i/m$. The arcs are disjoint and each
contains at least $N\xi$ points, which grows to infinity. Set
$$
\lambda_i=(j_i-j_*)/A,\quad \delta_i=p(j_i)-p(j_*),\mbox{ and } w_i=\alpha^{f(j_i)-f(j_*)}.
$$
The condition in the selection of $(j_i,\rho_i)$ gives $v_i\equiv i\bmod m$ with 
$$
\left|\lambda_i-v_i/(mq)\right|\le\frac{1}{4mq}.
$$ 
As $|\lambda_i|<1/(3m\sqrt A)$, we have $|v_i|\le mq/2$. Repeated residues give $\rho_iw_i\equiv\rho_*\bmod Q$, and $z-1=-c/b$ gives $z\equiv1\bmod{Q^q}$ since $q\le d$.


\subsection{Heights and conclusion}
By range of a variable on $S$ we mean its maximum minus its minimum. 

On $S$, the range of $x+\lambda\cdot y$ is at most $2+2/m+K/(2mq)$, which is bounded by $4$. We observe that the exponent of $\alpha_k$ in $|z^xw^y|$ is
$$
n_k=e_k(x+\lambda\cdot y)+\sum_i y_i\delta_{ik}.
$$
Since $y\ge0$ and $|y|\le K$, the last sum divided by $K$ is a convex combination of
$\delta_{0k},\ldots,\delta_{m-1,k}$. These lie in a shifted interval of length $1/m$ and we conclude that 
$$
\sum_i y_i\delta_{ik} \le K/m.
$$ 
Multiplying by $\prod_k\alpha_k^{-\min_S n_k}$ clears the denominators of $z^xw^y$, which allows one to compute the height. Since $\sum_k\log\alpha_k\le W$, we obtain
$$
h_S(\psi)\le\sum_k\range_S(n_k)\log\alpha_k \le 4\log(ab)+\frac{K}{m} \log R \ll H+K E .
$$
We observe that $q\asymp H/W$, so, $h_S(\psi)/D=O(E)$ and $t/(m+1)=O(E)$. Also 
$$
m2^m/E\le(\log W)^2 W^{\log2-1}\to0.
$$ 
Lemma \ref{LemmaHeight} and the bound $t\ll W$ now give
$$
\frac{G}{2}=\frac{\log Q-t}{2}\le \frac{h_S(\psi)}{D}+\frac{t}{m+1}+O(m2^m)=O(E),
$$
which contradicts $G/E\to\infty$. This concludes the proof of Theorem \ref{ThmMain}. \qed

\section{Acknowledgements and use of AI}

Supported by ANID Fondecyt Regular grant 1230507 from Chile, and the National Center for Artificial Intelligence (CENIA) under Grant FB210017 Basal ANID. 

This work builds on ideas of \cite{Zhang} which was our starting point, although our proof ended up being rather different. In the process of writing this article, AI was used to study \cite{Zhang}, to explore possible directions, and to test the author's ideas, which eventually led to the results presented here.



\begin{thebibliography}{9}         

\bibitem{ErdosTuran} P. Erd\"os, P. Tur\'an, \emph{On a problem in the theory of uniform distribution. II}. Nederl. Akad. Wetensch., Proc. 51 (1948), 1262--1269 = Indagationes Math. 10, 406--413 (1948).

\bibitem{MurtyPasten} M.R. Murty, H. Pasten, \emph{Modular forms and effective Diophantine approximation}. J. Number Theory 133 (2013), no. 11, 3739--3754. 

\bibitem{Pasten} H. Pasten, \emph{Shimura curves and the abc conjecture}. J. Number Theory 254 (2024), 214--335.

\bibitem{StewartTijdeman} C. Stewart, R. Tijdeman, \emph{On the Oesterl\'e--Masser conjecture}. Monatsh. Math. 102 (1986), no. 3, 251--257.

\bibitem{StewartYu1} C. Stewart, K. Yu, \emph{On the abc conjecture}. Math. Ann. 291 (1991), no. 2, 225--230.

\bibitem{StewartYu2} C. Stewart, K. Yu, \emph{On the abc conjecture. II}. Duke Math. J. 108 (2001), no. 1, 169--181.


\bibitem{Zhang} R. Zhang, \emph{A subexponential upper bound for log c in the abc conjecture}. Preprint (2026)

\end{thebibliography}
\end{document}